\documentclass[12pt]{article}
\usepackage{amssymb}
\usepackage{mathrsfs}
\usepackage[hypertex]{hyperref}
\usepackage{amsfonts}
\usepackage{graphicx}
\usepackage{latexsym,amsmath,amssymb,amsfonts,amsthm}

\newcommand{\bcen}{\begin{center}}
\newcommand{\ecen}{\end{center}}
\newtheorem{theorem}{Theorem}[section]
\newtheorem{lemma}[theorem]{Lemma}

\newtheorem{corollary}[theorem]{Corollary}

\newtheorem{remark}[theorem]{Remark}
\newtheorem{example}[theorem]{Example}

\begin{document}
\setcounter{page}{1}
\title{Li-Yau type estimates for Dirichlet eigenvalues of the Witten-Laplacian}
\author{Jing Mao$^{\ast}$,~~~~Zijian Wang}

\date{}
\protect \footnotetext{\!\!\!\!\!\!\!\!\!\!\!\!{~MSC 2020:
58C40, 35P15.} }
\maketitle ~~~\\[-15mm]

\begin{center}
{\footnotesize Faculty of Mathematics and Statistics,\\
 Key Laboratory of Applied
Mathematics of Hubei Province, \\
Hubei University, Wuhan 430062, China\\
Key Laboratory of Intelligent Sensing System and Security (Hubei
University), Ministry of Education\\
Email: jiner120@163.com
 }
\end{center}


\begin{abstract}
Given the Euclidean $n$-space $\mathbb{R}^{n}$ (with the density
$e^{-\phi}$) and  a real valued $W^{2,\infty}$ function $\phi$, for
any bounded domain $\Omega$ in $\mathbb{R}^{n}$, we can show that
the average of the first $k$ Dirichlet eigenvalues of the
Witten-Laplacian
$\Delta_{\phi}:=\Delta-\langle\nabla\phi,\nabla\cdot\rangle$
satisfies the following Li-Yau type estimate
\begin{eqnarray*}
\frac{1}{k}\sum\limits_{i=1}^{k}\lambda_{i,\phi}(\Omega)\geq\left(\frac{c^{n+2}}{C^{n+1}}\right)^{2/n}\frac{n}{n+2}
\frac{4\pi^{2}}{\left(w_{n}|\Omega|_{n,\phi}\right)^{2/n}}\times
k^{2/n}-\mathcal{A},
\end{eqnarray*}
where any $ k\in\mathbb{Z}_{+}$ with $\mathbb{Z}_{+}$ the set of all
positive integers, $c=e^{-m_{1}}$ with
$m_{1}:=\mathrm{esssup}_{z\in\Omega}\phi(z)$ the essential supremum
of $\phi$, $C=e^{-m_{2}}$ with
$m_{2}:=\mathrm{essinf}_{z\in\Omega}\phi(z)$ the essential infimum,
$\mathcal{A}:=\mathrm{esssup}_{z\in\Omega}\Delta\phi(z)$ denotes the
essential supremum of $\Delta\phi$, $w_n$ denotes the volume of the
unit Euclidean ball in $\mathbb{R}^n$, and
$|\Omega|_{n,\phi}:=\int_{\Omega}e^{-\phi}dz$ denotes the weighted
volume of $\Omega$. Specially,  if the potential $\phi$ is
superharmonic (i.e. $\Delta\phi\leq0$) in $\Omega$, then
\begin{eqnarray*}
\frac{1}{k}\sum\limits_{i=1}^{k}\lambda_{i,\phi}(\Omega)\geq\left(\frac{c^{n+2}}{C^{n+1}}\right)^{2/n}\frac{n}{n+2}
\frac{4\pi^{2}}{\left(w_{n}|\Omega|_{n,\phi}\right)^{2/n}}\times
k^{2/n},\qquad \forall k\in\mathbb{Z}_{+}.
\end{eqnarray*}
 This conclusion obviously improves the main
result in Li-Yau's influential article [Commun. Math. Phys. {\bf 88}
(1983) 309--318] to the weighted setting. Besides, two related open
problems were proposed for readers who have interest in this topic.
 \end{abstract}


\section{Introduction} \label{sect1}
\renewcommand{\thesection}{\arabic{section}}
\renewcommand{\theequation}{\thesection.\arabic{equation}}
\setcounter{equation}{0}

Given an $n$-dimensional Riemannian manifold $M^{n}$ and a bounded
domain $\Omega\subseteq M^n$ with boundary $\partial\Omega$, one can
consider the Dirichlet eigenvalue problem of the Laplacian $\Delta$
as follows
\begin{eqnarray} \label{eigen-D}
\left\{
\begin{array}{ll}
\Delta u+\lambda u=0\qquad & \mathrm{in}~\Omega\subseteq M^{n}, \\[0.5mm]
u=0 \qquad & \mathrm{on}~{\partial\Omega},
\end{array}
\right.
\end{eqnarray}
which is actually to find all possible real numbers $\lambda$ such
that the problem (\ref{eigen-D}) has nontrivial solutions. When
$M^n$ is chosen to be $M^{n}=\mathbb{R}^3$, the mathematical model
(\ref{eigen-D}) can be used to described the vibration of fixed
membrane, and this is the reason why in literature (\ref{eigen-D})
is called the \emph{fixed membrane problem}.

It is well-known that $-\Delta$ in the problem (\ref{eigen-D}) only
has discrete spectrum, and all the elements (i.e. eigenvalues) in
the discrete spectrum can be listed non-decreasingly as follows
\begin{eqnarray*}
0<\lambda_{1}(\Omega)<\lambda_{2}(\Omega)\leq\lambda_{3}(\Omega)\leq\cdots\uparrow+\infty.
\end{eqnarray*}
A natural question is:
 \begin{itemize}
  \item \emph{How does the above sequence of
Dirichlet eigenvalues of the Laplacian go to infinity?}
\end{itemize}
This question actually concerns the distribution of large Dirichlet
eigenvalues. In the 1910s, H. Weyl \cite{WH} gave the following
asymptotics
\begin{eqnarray}  \label{as-D}
\lambda_{k}(\Omega)=C_{W,n}(\Omega)k^{2/n}+\circ\left(k^{2/n}\right),\qquad
k\rightarrow+\infty,
\end{eqnarray}
where, as called in our previous work \cite{FMI}, $C_{W,n}$ is the
Weyl constant given as
\begin{eqnarray*}
C_{W,n}=C_{W,n}(\Omega):=\frac{4\pi^{2}}{\left(w_{n}|\Omega|_{n}\right)^{2/n}},
\end{eqnarray*}
with $w_n$ the volume of the unit Euclidean ball in $\mathbb{R}^n$.
Here, as the usage of notations in \cite{CM1}, $|\Omega|_{n}$ stands
for the Hausdorff $n$-measure of the domain $\Omega$, and this
notation convention will also be used in this sequel. Similarly,
$|\partial\Omega|_{n-1}$ would stand for the Hausdorff
$(n-1)$-measure of the boundary $\partial\Omega$.

On the domain $\Omega$, one can also consider the Neumann eigenvalue
problem
\begin{eqnarray} \label{eigen-N}
\left\{
\begin{array}{ll}
\Delta u+\mu u=0\qquad & \mathrm{in}~\Omega\subseteq M^{n}, \\[0.5mm]
\frac{\partial u}{\partial\nu}=0 \qquad &
\mathrm{on}~{\partial\Omega},
\end{array}
\right.
\end{eqnarray}
where $\nu$ denotes the outward unit normal vector field along the
boundary\footnote{~Generally, when considering eigenvalue problems
of elliptic operators, the regularity requirement (of the boundary
$\partial\Omega$) for the Dirichlet case is weaker than that of the
Neumann case. For instance, for the Dirichlet eigenvalue problem
(\ref{eigen-D}) of the Laplacian, one does not need to impose extra
boundary regularity assumption, while for the Neumann eigenvalue
problem (\ref{eigen-N}) of the Laplacian, $\partial\Omega$ is
usually assumed to be Lipschitz continuous. Of course, if one's
attention is not on seeking the lowest regularity assumption for the
boundary $\partial\Omega$ such that the Dirichlet or Neumann
eigenvalue problem considered works well, then one can assume that
$\partial\Omega$ is smooth for the purpose of avoiding excessive
focus on the regularity of $\partial\Omega$ -- which is not central
to the topic of this paper.} $\partial\Omega$. The eigenvalue
problem (\ref{eigen-N}) is known as the \emph{free membrane problem}
and it is also well-known that $-\Delta$ in the problem
(\ref{eigen-N}) only has discrete spectrum, with all the eigenvalues
in the discrete spectrum listed non-decreasingly as follows
\begin{eqnarray*}
0=\mu_{1}(\Omega)<\mu_{2}(\Omega)\leq\mu_{3}(\Omega)\leq\cdots\uparrow+\infty.
\end{eqnarray*}
The Neumann eigenvalues in the above sequence satisfy the Weyl
asymptotics (see also \cite{WH})
\begin{eqnarray}  \label{as-N}
\mu_{k}(\Omega)\sim C_{W,n}(\Omega)k^{2/n},\qquad
k\rightarrow+\infty.
\end{eqnarray}
The asymptotics (\ref{as-D}) and (\ref{as-N}) suggest that maybe it
is feasible to compare $\lambda_{k}(\Omega)$, $\mu_{k}(\Omega)$ with
$C_{W,n}(\Omega)\cdot k^{2/n}$ as $k$ large enough.

In fact, in the 1950s, G. P\'{o}lya \cite{PG1} conjectured that for
a bounded domain $\Omega$ in $\mathbb{R}^{n}$, it should hold
\begin{eqnarray} \label{PC}
\mu_{k+1}(\Omega)\leq C_{W,n}(\Omega)\cdot
k^{2/n}\leq\lambda_{k}(\Omega), \qquad \forall k\in\mathbb{Z}_{+}.
\end{eqnarray}
Today (\ref{PC}) is known as P\'{o}lya's conjecture, and it still
remains open.

Since the proposal of P\'{o}lya's conjecture, there are some
progress arisen. In 1956, G. P\'{o}lya \cite{PG2} proved this
conjecture for the Dirichlet problem in the situation that $\Omega$
tiles the plane, and provided a partial result for the Neumann
problem, completed in 1966 by R. Kellner \cite{KR}. Some classes of
non-tiling Euclidean domains have been constructed on which
P\'{o}lya's conjecture hold -- see e.g. \cite{LA, FI, HW}. Until
several years ago, to the best of our knowledge, the first and
successful attempt on non-tiling situation due to N. Filonov, M.
Levitin, I. Polterovich, D. A. Sher in \cite{FLPS}, where they have
used rigorous mathematical deduction (with the help of
computer-assisted finite-frequency step) to firstly show that
P\'{o}lya's conjecture holds on planar disks and any planar secular
sector for both Dirichlet and Neumann cases, while on balls of any
dimension only for the Dirichlet case. Recently, the Neumann case of
higher dimensional Euclidean balls has been claimed to be solved
independently by N. Filonov, M. Levitin, I. Polterovich, D. A. Sher
\cite{FLPS2} and Y.T. Li \cite{LYT}. The artificial intelligence
(AI) developed so fast within the last two years, especially the big
explosion within the last several months. By the usage of AI tools,
so many progress emerged in nearly every field of mathematics, and
so many new manuscripts posted on arXiv everyday. In this AI era,
some partial answers to P\'{o}lya's conjecture (\ref{PC}) have been
claimed -- see e.g. \cite{HJLW, TW}.

The study of extremum problems is a hot and important topic in
Spectral Geometry. Two classical problems in this study are
\begin{eqnarray} \label{DM}
\min\{\lambda_{k}(\Omega)||\Omega|_{n}=const.,~\Omega\subset\mathbb{R}^n\},\qquad
k\in\mathbb{Z}_{+},
\end{eqnarray}
and
\begin{eqnarray} \label{NM}
\max\{\mu_{k+1}(\Omega)||\Omega|_{n}=const.,~\Omega\subset\mathbb{R}^n\},\qquad
k\in\mathbb{Z}_{+}.
\end{eqnarray}
Problems (\ref{DM}) and (\ref{NM}) are known as \emph{spectral
isoperimetric problems} among geometers, and were solved for $k=1,2$
--- Faber-Krahn spectral isoperimetric inequality \cite{GF, EK1}
(i.e. Dirichlet case, $k=1$), Hong-Krahn-Szeg\H{o} spectral
isoperimetric inequality \cite{IH,EK2} (i.e. Dirichlet case, $k=2$),
Szeg\H{o}-Weinberger inequality spectral isoperimetric \cite{GS,HFW}
(i.e. Neumann case, $k=1$), Bucur-Henrot's result on the
maximization of the second nonzero Neumann eigenvalue under the
constraint of fixed volume \cite{BH} (i.e. Neumann case, $k=2$).
These spectral isoperimetric conclusions tell us that P\'{o}lya's
conjecture (\ref{PC}) hold for $k=1,2$. However, for $k\geq3$,
problems (\ref{DM}) and (\ref{NM}) are still open so far. We wish to
mention our previous work \cite[Section 1]{CM} to readers, where a
detailed introduction to these spectral isoperimetric conclusions
has been given.

Inspired by the importance of isoperimetric problems in Spectral
Geometry and also their nice application in partially verifying
P\'{o}lya's conjecture (\ref{PC}), in \cite{CM1} the following
Dirichlet eigenvalue problem
\begin{eqnarray} \label{eigen-D11}
\left\{
\begin{array}{ll}
\Delta_{\phi}u+\lambda u=0\qquad & \mathrm{in}~\Omega\subseteq M^{n}, \\[0.5mm]
u=0 \qquad & \mathrm{on}~{\partial\Omega},
\end{array}
\right.
\end{eqnarray}
has been considered, where, as before, $\Omega$ is a bounded domain
(with boundary $\partial\Omega$) in a given Riemannian $n$-manifold.
Moreover, $\Delta_{\phi}$ is the Witten-Laplacian (also called the
\emph{drifting Laplacian} or the \emph{weighted Laplacian}) given by
\begin{eqnarray*}
\Delta_{\phi}:=\Delta-\langle\nabla\phi,\nabla\cdot\rangle,
\end{eqnarray*}
with $\phi$ a real-valued function defined on $M^n$. Clearly, if
$\phi=const.$ is constant, then $\Delta_{\phi}=\Delta$, and the
eigenvalue problem (\ref{eigen-D11}) would degenerate into
(\ref{eigen-D}). Speaking roughly, (\ref{eigen-D11}) might be seen
as a weighted improvement of the classical fixed membrane problem
(\ref{eigen-D}).

As mentioned in \cite{CM}, we wish to define a notion ``\textbf{The
space of acceptable functions}" (SAF) for the eigenvalue problem
(\ref{eigen-D11}), which are all possible functions such that
$W^{1,2}_{0,\phi}(\Omega)\hookrightarrow L^{2}_{\phi}(\Omega)$ is
compact embedding, and the Witten-Laplacian $\Delta_{\phi}$ can be
well-defined in the sense of weak derivatives. We wish to point out
that there are many kinds of functions belonging to the SAF. For
instance, $\phi\in C^{\infty}(\overline{\Omega})$, $\phi\in
W^{1,\infty}(\Omega)$, $\phi\in W^{2,\infty}(\Omega)$, and so on.
Here, as the usage of notations in \cite{CM1},
$W^{1,2}_{0,\phi}(\Omega)$ stands for a Sobolev space, which is the
completion of the set of smooth functions (with compact support)
$C^{\infty}_{0}(\Omega)$ under the following Sobolev norm
\begin{eqnarray*}  \label{Sobo-1}
\|f\|^{\phi}_{1,2}:=\left(\int_{\Omega}f^{2}e^{-\phi}dv+\int_{\Omega}|\nabla
f|^{2}e^{-\phi}dv\right)^{1/2}=\left(\int_{\Omega}f^{2}d\eta+\int_{\Omega}|\nabla
f|^{2}d\eta\right)^{1/2},
\end{eqnarray*}
with $d\eta=e^{-\phi}dv$ the weighted measure and $dv$ the volume
element of $M^n$. Besides, $L^{2}_{\phi}(\Omega)$ denotes the space
of all functions $f$ defined on $\Omega$ such that
\begin{eqnarray*}
 \int_{\Omega}f^{2}e^{-\phi}dv<\infty,
 \end{eqnarray*}
i.e. the space of all $L^2$ integrable functions (with respect to
the weighted measure $d\eta:=e^{-\phi}dv$) defined on $\Omega$. As
explained in \cite[p. 1248]{CM1}, one knows that under the SAF
condition the Witten-Laplacian $-\Delta_{\phi}$ in (\ref{eigen-D11})
only has discrete spectrum and all eigenvalues in this discrete
spectrum can be listed non-decreasingly as follows
\begin{eqnarray} \label{sequen-1}
0<\lambda_{1,\phi}(\Omega)<\lambda_{2,\phi}(\Omega)\leq\lambda_{3,\phi}(\Omega)\leq\cdots\uparrow\infty.
\end{eqnarray}
Besides, each eigenvalue $\lambda_{i,\phi}(\Omega)$
 in the sequence (\ref{sequen-1}) was repeated
according to its multiplicity (which is finite and equals the
dimension of the eigenspace of $\lambda_{i,\phi}(\Omega)$,
$i\in\mathbb{Z}_{+}$). Moreover, the characterization of each
eigenvalue $\lambda_{i,\phi}(\Omega)$ can be well given -- \cite[p.
1248]{CM1} for details.

The weighted version of (\ref{eigen-N}) for the Witten-Laplacian has
also been considered in \cite[p. 1255]{CM1}, which is called the
Neumann eigenvalue problem of the Witten-Laplacian. As also
mentioned in \cite{CM}, we can also define the SAF for this Neumann
eigenvalue problem. As explained in \cite[pp. 1255-1256]{CM1}, the
existence of discrete spectrum can be obtained, and all the
eigenvalues can be listed non-decreasingly as follows
\begin{eqnarray} \label{sequen-2}
0=\mu_{1,\phi}(\Omega)<\mu_{2,\phi}(\Omega)\leq\mu_{3,\phi}(\Omega)\leq\cdots\uparrow\infty.
\end{eqnarray}
Each eigenvalue $\mu_{i,\phi}(\Omega)$
 in the sequence (\ref{sequen-2}) was repeated
according to its multiplicity, and the characterization of each
eigenvalue $\mu_{i,\phi}(\Omega)$ can be well given.

Under suitable assumptions for the potential function $\phi$ and the
constraint of fixed weighted volume, those classical spectral
isoperimetric inequalities in \cite{GF, IH, EK1, EK2, GS, HFW} have
been improved to the weighted setting by Chen-Mao \cite{CM1} within
the past two years. Therefore, our previous work \cite{CM1} also
gives a partial answer to the P\'{o}lya's conjecture (\ref{PC}).

In the 1980s, by using the Fourier transform and an observation of
L. H\"{o}rmander (\cite[Lemma 1]{LY}), P. Li and S. T. Yau \cite{LY}
gave a uniformly lower bound estimate for the average of the first
$k$ Dirichlet eigenvalues of the Laplacian as follows
\begin{eqnarray} \label{LY-1}
\frac{1}{k}\sum\limits_{i=1}^{k}\lambda_{i}(\Omega)\geq\frac{n}{n+2}
\frac{4\pi^{2}}{\left(w_{n}|\Omega|_{n}\right)^{2/n}}\times k^{2/n},
\qquad \forall k\in\mathbb{Z}_{+},
\end{eqnarray}
with $\Omega\subset\mathbb{R}^n$ a bounded domain, which directly
implies
\begin{eqnarray} \label{LY-2}
\lambda_{k}(\Omega)\geq\frac{n}{n+2}\times C_{W,n}(\Omega)\cdot
k^{2/n}, \qquad \forall k\in\mathbb{Z}_{+}.
\end{eqnarray}
Li-Yau's lower bound estimate (\ref{LY-2}) is close to the one
suggested by P\'{o}lya's conjecture (\ref{PC}) as $n$ large enough,
and is sharp in the sense of Weyl asymptotics.

\begin{remark}
\rm{ A. Laptev \cite{LA} showed that the lower bound estimate
(\ref{LY-2}) may also be obtained from the results in \cite{BFA},
and this is the reason why in some of the literature this estimate
was called \emph{Berezin-Li-Yau estimate}. Besides, it was also
shown in \cite[Corollary 2.6]{LA} that the estimate (\ref{LY-2}) is
a corollary of general (sharp) trace inequalities for convex
functions of operators.}
 \end{remark}

 There are some improvements to Li-Yau's estimates -- see e.g.
 \cite{AF, GLM, WT} by adding lower order terms, and e.g. \cite{ChY, FMI, IL} by
 adding error term in the non-Euclidean case (i.e. considering the Dirichlet eigenvalue problem of the Laplacian on bounded
 domains in a non-Euclidean space).

A natural question is:

\begin{itemize}
\item \emph{Could Li-Yau's approach shown in \cite{LY} be used to derive uniformly upper bounds for Neumann eigenvalues of the Laplacian?}
\end{itemize}
The answer is affirmative. To the best of our knowledge, the first
attempt is due to P. Kr\"{o}ger \cite{KP1}, and since then some
enhancements to Kr\"{o}ger's uniformly upper bound estimate (in
\cite{KP1}) have been given --- e.g. for a class of convex Euclidean
$n$-domains ($n\geq2$) with prescribed diameter, P. Kr\"{o}ger
\cite{KP2} gave a uniformly sharp upper bound for $k$-th Neumann
eigenvalues $\mu_{k}$, and very recently (in April 2026), this upper
bound was enhanced in \cite{BGH} by the usage of the Brunn-Minkowski
inequality for convex bodies.

For the eigenvalue sequence (\ref{sequen-1}) of the Dirichlet
eigenvalue problem (\ref{eigen-D11}) of the Witten-Laplacian, it is
also natural to consider the distribution of large eigenvalues.
Following Weyl's approach \cite{WH}, it is not hard to get (see e.g.
the formula (2.8) of \cite{GA})
 \begin{eqnarray} \label{was}
\lambda_{k,\phi}(\Omega)\sim\frac{4\pi^{2}}{\left(w_{n}|\Omega|_{n,\phi}\right)^{2/n}}k^{2/n},\qquad
k\rightarrow+\infty,
 \end{eqnarray}
for any bounded domain $\Omega\subset\mathbb{R}^n$, where, using a
notation as in \cite{CM1},
$|\Omega|_{n,\phi}:=\int_{\Omega}e^{-\phi}dv$ denotes the weighted
volume of $\Omega$. Define \emph{the weighted Weyl constant}
$C^{\phi}_{W,n}$ given as
\begin{eqnarray*}
C^{\phi}_{W,n}=C^{\phi}_{W,n}(\Omega):=\frac{4\pi^{2}}{\left(w_{n}|\Omega|_{n,\phi}\right)^{2/n}}.
\end{eqnarray*}
Then the asymptotic formula (\ref{was}) is equivalent with
\begin{eqnarray*}
\lambda_{k,\phi}(\Omega)\sim C^{\phi}_{W,n}(\Omega)k^{2/n},\qquad
k\rightarrow+\infty.
\end{eqnarray*}
This fact invokes us to ask:
\begin{itemize}
\item \emph{For the Dirichlet eigenvalue problem (\ref{eigen-D11}) of the Witten-Laplacian, is it possible to get Li-Yau type estimates?}
\end{itemize}
The purpose of this paper is trying to give an answer to the above
question, and we are successful in doing this (see Theorem
\ref{Mtheorem} and Corollary \ref{coro-1}).

The paper is organized as follows. Our results will be stated in
Section \ref{sect2}. A weighted version of L. H\"{o}rmander's lemma
(i.e. \cite{LY}) will be given in Section \ref{sect3}. The proof of
our Li-Yau type estimate for Dirichlet eigenvalues of the
Witten-Laplacian will be shown in Section \ref{sect4}.

\section{Statement of our results} \label{sect2}
\renewcommand{\thesection}{\arabic{section}}
\renewcommand{\theequation}{\thesection.\arabic{equation}}
\setcounter{equation}{0}

Throughout this paper, as before, let $\mathbb{Z}_{+}$ be the set of
all positive integers,
 $c=e^{-m_{1}}$ with
$m_{1}:=\mathrm{esssup}_{z\in\Omega}\phi(z)$, $C=e^{-m_{2}}$ with
$m_{2}:=\mathrm{essinf}_{z\in\Omega}\phi(z)$, $w_n$ denotes the
volume of the unit Euclidean ball in $\mathbb{R}^n$,
$\mathcal{A}:=\mathrm{esssup}_{z\in\Omega}\Delta\phi(z)$ denotes the
essential supremum of $\Delta\phi$, and
$|\Omega|_{n,\phi}:=\int_{\Omega}e^{-\phi}dv$ denotes the weighted
volume of $\Omega$. We can prove the following Li-Yau type estimate.

\begin{theorem} [Main theorem] \label{Mtheorem}  For any bounded domain $\Omega$ in
$\mathbb{R}^{n}$, the average of the first $k$ Dirichlet eigenvalues
 of the Witten-Laplacian $\Delta_{\phi}$
satisfies
\begin{eqnarray*}
\frac{1}{k}\sum\limits_{i=1}^{k}\lambda_{i,\phi}(\Omega)\geq\left(\frac{c^{n+2}}{C^{n+1}}\right)^{2/n}\frac{n}{n+2}
\frac{4\pi^{2}}{\left(w_{n}|\Omega|_{n,\phi}\right)^{2/n}}\times
k^{2/n}-\mathcal{A}, \qquad \forall k\in\mathbb{Z}_{+},
\end{eqnarray*}
 where the potential function $\phi$ is at least $W^{2,\infty}$ on
 $\Omega$, i.e. $\phi$ has at least the regularity $\phi\in
 W^{2,\infty}(\Omega)$. Specially,  if the potential $\phi$ is
superharmonic in $\Omega$, then
\begin{eqnarray*}
\frac{1}{k}\sum\limits_{i=1}^{k}\lambda_{i,\phi}(\Omega)\geq\left(\frac{c^{n+2}}{C^{n+1}}\right)^{2/n}\frac{n}{n+2}
\frac{4\pi^{2}}{\left(w_{n}|\Omega|_{n,\phi}\right)^{2/n}}\times
k^{2/n},\qquad \forall k\in\mathbb{Z}_{+}.
\end{eqnarray*}
\end{theorem}

Using directly the nondecreasing monotonicity of the sequence
(\ref{sequen-1}) of eigenvalues, it gives:

\begin{corollary} \label{coro-1}
Under the setting of Theorem \ref{Mtheorem}, one has
\begin{eqnarray*}
\lambda_{k,\phi}(\Omega)\geq\left(\frac{c^{n+2}}{C^{n+1}}\right)^{2/n}\frac{n}{n+2}
\frac{4\pi^{2}}{\left(w_{n}|\Omega|_{n,\phi}\right)^{2/n}}\times
k^{2/n}-\mathcal{A}, \qquad \forall k\in\mathbb{Z}_{+}.
\end{eqnarray*}
 That is, $\lambda_{k,\phi}(\Omega)$ satisfies
  \begin{eqnarray*}
\lambda_{k,\phi}(\Omega)\geq\left(\frac{c^{n+2}}{C^{n+1}}\right)^{2/n}\frac{n}{n+2}\times
C^{\phi}_{W,n}(\Omega)\cdot k^{2/n}-\mathcal{A}
  \end{eqnarray*}
  for any $k\in\mathbb{Z}_{+}$. Specially,  if the potential $\phi$ is
superharmonic in $\Omega$, then
\begin{eqnarray*}
\lambda_{k,\phi}(\Omega)\geq\left(\frac{c^{n+2}}{C^{n+1}}\right)^{2/n}\frac{n}{n+2}\times
C^{\phi}_{W,n}(\Omega)\cdot k^{2/n}, \qquad \forall
k\in\mathbb{Z}_{+}.
\end{eqnarray*}
\end{corollary}

One easily knows that if $\phi=const.$ is a constant function, then
$\phi$ is harmonic (i.e. $\mathcal{A}=0$), $c\equiv C$,
$|\Omega|_{n,\phi}=C|\Omega|_{n}$, the Witten-Laplacian
$\Delta_{\phi}$ degenerates into the usual Laplacian $\Delta$,
$\lambda_{i,\phi}(\Omega)=\lambda_{i}(\Omega)$,
$i\in\mathbb{Z}_{+}$, and moreover, the estimates in Theorem
\ref{Mtheorem} and Corollary \ref{coro-1} would become directly the
 Li-Yau's lower bound estimates (\ref{LY-1})-(\ref{LY-2}).

\begin{remark}
\rm{ For a given potential $\phi$, if $m_{2}\rightarrow m_{1}$, i.e.
$c\rightarrow C$, then it is not hard to check
\begin{eqnarray} \label{asmp-1}
\left(\frac{c^{n+2}}{C^{n+1}}\right)^{2/n}\frac{n}{n+2}
\frac{4\pi^{2}}{\left(w_{n}|\Omega|_{n,\phi}\right)^{2/n}}\times
k^{2/n}\rightarrow\frac{n}{n+2}\times C_{W,n}(\Omega)\cdot k^{2/n}.
\end{eqnarray}
This asymptotic (\ref{asmp-1}) makes sense -- see Example \ref{ex-1}
where the eigenvalue problem (\ref{eigen-D11}) with $\Omega=(0,L)$
and $\phi(x)=ax$ has been investigated, with $a$ a nonzero constant,
and it is easy to see that the above asymptotic discussion works
when $a\rightarrow0$. }
\end{remark}

\begin{remark}
\rm{ In fact, there exist some uniformly lower bound estimates for
the average $k^{-1}\sum_{i=1}^{k}\lambda_{i,\phi}(\Omega)$ of the
first $k$ Dirichlet eigenvalues of the Witten-Laplacian (see e.g.
\cite{FGJ, GM}). However, to the best of our knowledge, those lower
bounds consist of some constant multiplying $C_{W,n}(\Omega)\cdot
k^{2/n}$ plus correction terms (involving the potential function
$\phi$ and its derivatives). Our Theorem \ref{Mtheorem} should be
the first time to put $C^{\phi}_{W,n}(\Omega)\cdot k^{2/n}$ in a
possible uniformly lower bound for the average
$k^{-1}\sum_{i=1}^{k}\lambda_{i,\phi}(\Omega)$, which we think it is
natural from the viewpoint of the asymptotic formula (\ref{was}). }
\end{remark}

\begin{remark}
\rm{ One might improve the coefficient
$\left(c^{n+2}/C^{n+1}\right)^{2/n}$ a little bit by refining some
calculations in the proof of Theorem \ref{Mtheorem} shown in Section
\ref{sect4}. However, using the approach of our manuscript here
could not essentially solve the related \textbf{Problem A} below.
Based on this reason, we wish to keep uniformly  lower bound
estimates in Theorem \ref{Mtheorem} as our main conclusions here. }
\end{remark}

For a bounded domain $\Omega\subset\mathbb{R}^n$, if
$\phi(x)=a|x|^2$ with $a$ a nonzero constant, then it would give
interesting estimates by using Theorem \ref{Mtheorem} and Corollary
\ref{coro-1} directly.

\begin{corollary}  \label{coro-3}
For a bounded domain $\Omega\subset\mathbb{R}^n$ and
$\phi(x)=a|x|^2$ with  a nonzero constant $a$, one has:

 \noindent (1)
If $a>0$, then
\begin{eqnarray*}
\frac{1}{k}\sum\limits_{i=1}^{k}\lambda_{i,\phi}(\Omega)\geq\left(e^{a[(n+1)r^{2}_{\mathrm{min}}-(n+2)r^{2}_{\mathrm{max}}]}\right)^{2/n}\frac{n}{n+2}
\frac{4\pi^{2}}{\left(w_{n}\int_{\Omega}e^{-a|x|^{2}}dx\right)^{2/n}}\cdot
k^{2/n}-2an,  \quad \forall k\in\mathbb{Z}_{+},
 \end{eqnarray*}
 and
 \begin{eqnarray*}
\lambda_{k,\phi}(\Omega)\geq\left(e^{a[(n+1)r^{2}_{\mathrm{min}}-(n+2)r^{2}_{\mathrm{max}}]}\right)^{2/n}\frac{n}{n+2}
\frac{4\pi^{2}}{\left(w_{n}\int_{\Omega}e^{-a|x|^{2}}dx\right)^{2/n}}\times
k^{2/n}-2an,  \qquad \forall k\in\mathbb{Z}_{+},
 \end{eqnarray*}
 where $r_{\mathrm{min}}:=\inf_{x\in\Omega}|x|$,
 $r_{\mathrm{max}}=\sup_{x\in\Omega}|x|$.

\noindent (2) If $a<0$, then
\begin{eqnarray*}
\frac{1}{k}\sum\limits_{i=1}^{k}\lambda_{i,\phi}(\Omega)\geq\left(e^{a[(n+1)r^{2}_{\mathrm{max}}-(n+2)r^{2}_{\mathrm{min}}]}\right)^{2/n}\frac{n}{n+2}
\frac{4\pi^{2}}{\left(w_{n}\int_{\Omega}e^{-a|x|^{2}}dx\right)^{2/n}}\cdot
k^{2/n}-2an,  \quad \forall k\in\mathbb{Z}_{+},
 \end{eqnarray*}
 and
 \begin{eqnarray*}
\lambda_{k,\phi}(\Omega)\geq\left(e^{a[(n+1)r^{2}_{\mathrm{max}}-(n+2)r^{2}_{\mathrm{min}}]}\right)^{2/n}\frac{n}{n+2}
\frac{4\pi^{2}}{\left(w_{n}\int_{\Omega}e^{-a|x|^{2}}dx\right)^{2/n}}\times
k^{2/n}-2an,  \qquad \forall k\in\mathbb{Z}_{+}.
 \end{eqnarray*}
\end{corollary}

\begin{remark}
\rm{ Specially, when $a=1/2$, the density
$e^{-a|x|^2}=e^{-|x|^{2}/2}$ is called the Gaussian density. }
\end{remark}

\begin{remark}
\rm{ If $\Omega=B_{o}(R)$ is the ball with center at the origin
$o\in\mathbb{R}^n$ and of radius $R$, then $r_{\mathrm{min}}=0$ and
$r_{\mathrm{max}}=R$. Consequently, for the ball $B_{o}(R)$ with
density $e^{-a|x|^2}$,  by applying Corollary \ref{coro-3} directly,
we have:
\begin{itemize}
\item If $a>0$, then
\begin{eqnarray*}
\frac{1}{k}\sum\limits_{i=1}^{k}\lambda_{i,\phi}(\Omega)\geq
e^{-2a(n+2)R^{2}/n}\cdot\frac{n}{n+2}
\frac{4\pi^{2}}{\left(w_{n}\int_{\Omega}e^{-a|x|^{2}}dx\right)^{2/n}}\times
k^{2/n}-2an,  \qquad \forall k\in\mathbb{Z}_{+},
 \end{eqnarray*}
 and
\begin{eqnarray*}
\lambda_{k,\phi}(\Omega)\geq e^{-2a(n+2)R^{2}/n}\cdot\frac{n}{n+2}
\frac{4\pi^{2}}{\left(w_{n}\int_{\Omega}e^{-a|x|^{2}}dx\right)^{2/n}}\times
k^{2/n}-2an,  \qquad \forall k\in\mathbb{Z}_{+}.
 \end{eqnarray*}

 \item If $a<0$, then
\begin{eqnarray*}
\frac{1}{k}\sum\limits_{i=1}^{k}\lambda_{i,\phi}(\Omega)\geq
e^{2a(n+1)R^{2}/n}\cdot\frac{n}{n+2}
\frac{4\pi^{2}}{\left(w_{n}\int_{\Omega}e^{-a|x|^{2}}dx\right)^{2/n}}\times
k^{2/n}-2an,  \qquad \forall k\in\mathbb{Z}_{+},
 \end{eqnarray*}
 and
\begin{eqnarray*}
\lambda_{k,\phi}(\Omega)\geq e^{2a(n+1)R^{2}/n}\cdot\frac{n}{n+2}
\frac{4\pi^{2}}{\left(w_{n}\int_{\Omega}e^{-a|x|^{2}}dx\right)^{2/n}}\times
k^{2/n}-2an,  \qquad \forall k\in\mathbb{Z}_{+}.
 \end{eqnarray*}
\end{itemize}
 }
\end{remark}

\begin{remark} \label{remark-e1}
\rm{ If $\Omega=B_{o}(R+\epsilon)\setminus B_{o}(R)$ with $\epsilon$
an arbitrary positive constant, and $\phi(x)=a|x|^2$ with $a$ a
nonzero constant,  then $r_{\mathrm{min}}=R$,
$r_{\mathrm{max}}=R+\epsilon$, and
\begin{eqnarray} \label{int-1}
\int_{\Omega}e^{-a|x|^{2}}dx=nw_{n}\int_{R}^{R+\epsilon}r^{n-1}e^{-ar^{2}}dr.
\end{eqnarray}
Specially, if $a>0$, the integral in (\ref{int-1}) becomes
\begin{eqnarray*}
\int_{\Omega}e^{-a|x|^{2}}dx=\frac{nw_{n}}{2}a^{-n/2}\left[\gamma\left(\frac{n}{2},a(R+\epsilon)^{2}\right)-\gamma\left(\frac{n}{2},aR^{2}\right)\right]
\end{eqnarray*}
with $\gamma(s,x)$ the lower incomplete Gamma function defined by
\begin{eqnarray*}
\gamma(s,x):=\int_{0}^{x}t^{s-1}e^{-t}dt,
\end{eqnarray*}
or equivalently,
  \begin{eqnarray*}
\int_{\Omega}e^{-a|x|^{2}}dx=\frac{nw_{n}}{2}a^{-n/2}\left[\Gamma\left(\frac{n}{2},aR^{2}\right)-\Gamma\left(\frac{n}{2},a(R+\epsilon)^{2}\right)\right]
\end{eqnarray*}
with $\Gamma(s,x)$ the upper incomplete Gamma function defined by
\begin{eqnarray*}
\Gamma(s,x):=\int_{x}^{\infty}t^{s-1}e^{-t}dt.
\end{eqnarray*}
Besides, for small $\epsilon$, using properties of the lower/upper
incomplete Gamma function, one has the following Taylor expansion
\begin{eqnarray*}
&&\frac{1}{nw_{n}}\int_{\Omega}e^{-a|x|^{2}}dx=\epsilon
R^{n-1}e^{-aR^{2}}+\frac{\epsilon^2}{2}R^{n-2}e^{-aR^{2}}\left[(n-1)-2aR^{2}\right]\\
&&\qquad\qquad\qquad\qquad
 +\frac{\epsilon^3}{6}e^{-aR^{2}}\left[(n-1)(n-2)R^{3}-2a(2n-1)R^{n-1}+4a^{2}R^{n+1}\right]+O(\epsilon^4),
\end{eqnarray*}
which implies that as $\epsilon\rightarrow0^{+}$,
$\lambda_{k,\phi}(B_{o}(R+\epsilon)\setminus
B_{o}(R))\rightarrow\infty$ for any $k\in\mathbb{Z}_{+}$, with
$\phi(x)=a|x|^2$, $a>0$.
 }
\end{remark}

If $e^{-\phi(x)}=\alpha |x|^{\beta}$, $\alpha>0$, $\beta\geq0$, i.e.
$\phi(x)=-\ln(\alpha|x|^{\beta})$, then it would also give
interesting estimates by using Theorem \ref{Mtheorem} and Corollary
\ref{coro-1} directly.

\begin{corollary} \label{coro-4}
For a bounded domain $\Omega\subset\mathbb{R}^n$, which does not
contain the origin $o$, $n\geq2$, and
$\phi(x)=-\ln(\alpha|x|^{\beta})$, $\alpha>0$, $\beta\geq0$, one
has:
\begin{eqnarray*}
\frac{1}{k}\sum\limits_{i=1}^{k}\lambda_{i,\phi}(\Omega)\geq\left(\frac{r^{n+2}_{\mathrm{min}}}{r^{n+1}_{\mathrm{max}}}\right)^{2\beta/n}\frac{n}{n+2}
\frac{4\pi^{2}}{\left(w_{n}\int_{\Omega}|x|^{\beta}dx\right)^{2/n}}\times
k^{2/n},  \qquad \forall k\in\mathbb{Z}_{+},
 \end{eqnarray*}
 and
\begin{eqnarray*}
\lambda_{k,\phi}(\Omega)\geq\left(\frac{r^{n+2}_{\mathrm{min}}}{r^{n+1}_{\mathrm{max}}}\right)^{2\beta/n}\frac{n}{n+2}
\frac{4\pi^{2}}{\left(w_{n}\int_{\Omega}|x|^{\beta}dx\right)^{2/n}}\times
k^{2/n},  \qquad \forall k\in\mathbb{Z}_{+}.
\end{eqnarray*}
\end{corollary}

\begin{remark}
\rm{ If $\beta=0$, then it is easy to see that $\phi(x)=-\ln\alpha$
is harmonic. For the case that $\beta>0$, by a direct calculation,
one can get that  $\phi(x)=-\ln(\alpha|x|^{\beta})$ is superharmonic
in the bounded domain $\Omega$ (which does not contain the origin
$o$). }
\end{remark}

\begin{remark}
\rm{ If $\Omega=B_{o}(R+\epsilon)\setminus B_{o}(R)$ with $\epsilon$
an arbitrary positive constant, $n\geq2$, and
$\phi(x)=-\ln(\alpha|x|^{\beta})$, $\alpha>0$, $\beta\geq0$,  then
$r_{\mathrm{min}}=R$, $r_{\mathrm{max}}=R+\epsilon$, and
 \begin{eqnarray*}
 \int_{\Omega}|x|^{\beta}dx=nw_{n}\int_{R}^{R+\epsilon}r^{n-1+\beta}dr=\frac{nw_{n}}{n+\beta}\left[(R+\epsilon)^{n+\beta}-R^{n+\beta}\right].
\end{eqnarray*}
By applying Corollary \ref{coro-4} directly, we have:
\begin{eqnarray*}
\frac{1}{k}\sum\limits_{i=1}^{k}\lambda_{i,\phi}(\Omega)\geq\left[\frac{R^{n+2}}{(R+\epsilon)^{n+1}}\right]^{2\beta/n}\frac{n}{n+2}\left(\frac{n+\beta}{n}\right)^{2/n}
\frac{4\pi^{2}}{\left[w^{2}_{n}\left((R+\epsilon)^{n+\beta}-R^{n+\beta}\right)\right]^{2/n}}\times
k^{2/n}
 \end{eqnarray*}
 for any $k\in\mathbb{Z}_{+}$, and
\begin{eqnarray*}
\lambda_{k,\phi}(\Omega)\geq\left[\frac{R^{n+2}}{(R+\epsilon)^{n+1}}\right]^{2\beta/n}\frac{n}{n+2}\left(\frac{n+\beta}{n}\right)^{2/n}
\frac{4\pi^{2}}{\left[w^{2}_{n}\left((R+\epsilon)^{n+\beta}-R^{n+\beta}\right)\right]^{2/n}}\times
k^{2/n}
\end{eqnarray*}
for any $k\in\mathbb{Z}_{+}$. Clearly, as
$\epsilon\rightarrow0^{+}$, it gives
\begin{eqnarray*}
\left[\frac{R^{n+2}}{(R+\epsilon)^{n+1}}\right]^{2\beta/n}\rightarrow
R^{2\beta/n}, \qquad
(R+\epsilon)^{n+\beta}-R^{n+\beta}\rightarrow0^{+},
\end{eqnarray*}
which implies that as $\epsilon\rightarrow0^{+}$,
$\lambda_{k,\phi}(B_{o}(R+\epsilon)\setminus
B_{o}(R))\rightarrow\infty$ for any $k\in\mathbb{Z}_{+}$, with
$\phi(x)=-\ln(\alpha|x|^{\beta})$, $\alpha>0$, $\beta\geq0$.
 }
\end{remark}

Our successful attempt in this paper, together with recent progress
on P\'{o}lya's conjecture (\ref{PC}) for the Laplacian (see e.g.
\cite{FLPS, FLPS2, FI, HW, HJLW}), inspires us to proposal the
following two open problems:

\vspace{2mm}

\noindent \textbf{Problem A}. \emph{In the case that the potential
function $\phi$ is superharmonic, is there some sharp quantity
$Q(n,\phi)$, depending only on the dimension $n$ and $\phi$, used to
improve uniformly lower bound estimates in Theorem \ref{Mtheorem}
and Corollary \ref{coro-1}? That is to say, we wish to find some
quantity $Q(n,\phi)$ such that the possible estimates
\begin{eqnarray*}
\frac{1}{k}\sum\limits_{i=1}^{k}\lambda_{i,\phi}(\Omega)\geq
Q(n,\phi)\cdot C^{\phi}_{W,n}(\Omega)\cdot k^{2/n}, \qquad \forall
k\in\mathbb{Z}_{+}
\end{eqnarray*}
and
 \begin{eqnarray*}
\lambda_{k,\phi}(\Omega)\geq Q(n,\phi) \cdot
C^{\phi}_{W,n}(\Omega)\cdot k^{2/n}, \qquad \forall
k\in\mathbb{Z}_{+}
 \end{eqnarray*}
are sharp.
 }

\begin{remark}
\rm{Maybe the sharp quantity $Q(n,\phi)$ involves integrals of
$\phi$ or $\phi$'s functions. }
\end{remark}

\noindent \textbf{Problem B}. (Weighted P\'{o}lya's conjecture) For
a bounded domain $\Omega$ in $\mathbb{R}^n$, if the potential
function $\phi$ is superharmonic, one should have
\begin{eqnarray*}
\mu_{k+1,\phi}(\Omega)\leq Q(n,\phi) \cdot
C^{\phi}_{W,n}(\Omega)\cdot k^{2/n}\leq\lambda_{k,\phi}(\Omega),
\qquad \forall k\in\mathbb{Z}_{+}.
\end{eqnarray*}

\begin{remark}
\rm{We believe that our success in this paper would  encourage
possible improvements of the existing results on Li-Yau's estimates
and their generalizations to the weighted setting, and we wish to
leave this kinds of attempts to readers who are interested in this
topic. }
\end{remark}

\section{A weighted version of L. H\"{o}rmander's lemma}  \label{sect3}
\renewcommand{\thesection}{\arabic{section}}
\renewcommand{\theequation}{\thesection.\arabic{equation}}
\setcounter{equation}{0}

We first have:

\begin{lemma} \label{lemma2-1}
Under the setting for the potential function $\phi$ as in Theorem
\ref{Mtheorem}, one can obtain
\begin{eqnarray*}
\int_{\Omega}|z|^{2}e^{-\phi(z)}dz\geq\frac{n}{n+2}M^{\frac{n+2}{n}}C^{-\frac{2}{n}}w_{n}^{-\frac{2}{n}},
\end{eqnarray*}
 where the constant $M$ is defined by (\ref{M-def}) below.
\end{lemma}

\begin{proof}
Since $\Omega\subset\mathbb{R}^n$ is bounded and $\phi$ is
$W^{1,\infty}$, one has $e^{-\phi}\leq C$ a.e. with $C=e^{-m_{2}}$.
Set
 \begin{eqnarray} \label{M-def}
 M:= \int_{\Omega}e^{-\phi(z)}dz.
 \end{eqnarray}
Clearly, $M\leq C|\Omega|_{n}$. Since $M$ is bounded, there should
exist a ball $B_{o}(R_1)$, with center at the origin
$o\in\mathbb{R}^n$ and of radius $R$, $E:=B_{o}(R_1)\cap\Omega$ such
that
 \begin{eqnarray}  \label{2-2}
 \int_{E}1dz=M/C.
 \end{eqnarray}
Let $E^{c}$ be the complement set of $E$ with respect to $\Omega$,
which definitely implies $E\cup E^{c}=\Omega$. Then one has
 \begin{eqnarray*}
\int_{\Omega}|z|^{2}e^{-\phi(z)}dz-\int_{E}C|z|^{2}dz &=& \int_{E^c}
|z|^{2}e^{-\phi(z)}dz+\int_{E}|z|^{2}e^{-\phi(z)}dz-\int_{E}
C|z|^{2}dz\\
&=& \int_{E^c} |z|^{2}e^{-\varphi(z)}dz+\int_{E}
|z|^{2}\left(e^{-\phi(z)}-C\right)dz\\
&\geq&R_{1}^{2}\left(\int_{E^c}e^{-\phi(z)}dz+\int_{E}\left(e^{-\phi(z)}-C\right)dz\right)\\
&=& R_{1}^{2}\left(\int_{\Omega}e^{-\phi(z)}dz-\int_{E}Cdz\right)\\
&=&0,
 \end{eqnarray*}
where the first inequality in the above expression holds since
$|z|^{2}\geq R_{1}^2$ in $E^c$, while $|z|^{2}\leq R_{1}^2$ in $E$,
and moreover, the last equality holds by  using the relation
(\ref{2-2}). It follows directly that
 \begin{eqnarray} \label{2-3}
\int_{\Omega}|z|^{2}e^{-\phi(z)}dz\geq\int_{E}C|z|^{2}dz.
\end{eqnarray}
On the other hand, there should exist a ball $B_{o}(r)$, with center
at the origin $o\in\mathbb{R}^n$ and of radius $r$, such that
\begin{eqnarray} \label{2-4}
r^n\omega_{n}=\int_{B_{o}(r)}1dz=\int_{E}dz=\frac{M}{C}.
\end{eqnarray}
Set $m:=|E-B_{o}(r)|_{n}=|B_{o}(r)- E|_{n}$. One knows that
$|z|^{2}\geq r^2$ on $E-B_{o}(r)$, while $|z|^{2}\leq r^2$ on
$B_{o}(r)-E$. So, we have from (\ref{2-4}) that
\begin{eqnarray*}
\int_{E-B_{o}(r)} |z|^{2}dz\geq r^{2}m\geq \int_{B_{o}(r)- E}
|z|^{2}dz,
\end{eqnarray*}
which implies
\begin{eqnarray}  \label{2-5}
\int_{E} |z|^{2}dz &\geq& \int_{B_{o}(r)}|z|^{2}dz\nonumber\\
&=&\frac{n}{n+2}r^{n+2}w_{n}.
\end{eqnarray}
It knows from (\ref{2-4}) that $r=(M/(C\omega_n))^{1/n}$.
Substituting this equality into (\ref{2-5}) yields
\begin{eqnarray*}
\int_{E}|z|^{2}dz
\geq\frac{n}{n+2}M^{\frac{n+2}{n}}C^{-\frac{n+2}{n}}\omega_{n}^{-\frac{2}{n}},
\end{eqnarray*}
which together with (\ref{2-3}) implies
\begin{eqnarray*}
\int_{\Omega}|z|^{2}e^{-\phi(z)}dz
\geq\frac{n}{n+2}M^{\frac{n+2}{n}}C^{-\frac{2}{n}}\omega_{n}^{-\frac{2}{n}}.
\end{eqnarray*}
This completes the proof.
\end{proof}

 Now, we can get a weighted version of L. H\"{o}rmander's lemma
(i.e. \cite[Lemma 1]{LY}) by using our Lemma \ref{lemma2-1} here.

\begin{lemma} ({\rm{A weighted version}}) \label{lemma2-2}
If $f$ is a real-valued function defined on $\mathbb{R}^n$ with
$0\leq f(z)\leq M_1$, and
 \begin{eqnarray*}
\int_{\mathbb{R}^n}|z|^{2}f(z)e^{-\phi(z)}dz\leq M_{2},
 \end{eqnarray*}
where the potential function $\phi$ is under the setting as in
Theorem \ref{Mtheorem}, then
 \begin{eqnarray*}
 \int_{\mathbb{R}^n}f(z)e^{-\phi(z)}dz\leq
 \left(CM_{1}\omega_n\right)^{\frac{2}{n+2}}(M_2)^\frac{n}{n+2}\left(\frac{n+2}{n}\right)^{\frac{n}{n+2}}.
\end{eqnarray*}
\end{lemma}

\begin{proof}
Set
 \begin{eqnarray*} \label{warpf}
g(z):=\left\{
\begin{array}{ll}
M_{1}, \qquad &|z|<R_{2},  \\[0.5mm]
0, \qquad & |z|\geq R_{2},
\end{array} \right.
\end{eqnarray*}
and then there should exist a ball $B_{o}(R_2)$, with center at the
origin $o\in\mathbb{R}^n$ and of radius $R_2$, such that
\begin{eqnarray}  \label{2-6}
\int_{\mathbb{R}^n}|z|^2g(z)e^{-\phi(z)}dz=\int_{B_{o}(R_2)}
|z|^2g(z)e^{-\phi(z)}dz=M_{2},
\end{eqnarray}
which directly implies
 \begin{eqnarray} \label{2-7}
 \int_{\mathbb{R}^n}|z|^{2}\left[f(z)-g(z)\right]e^{-\phi(z)}dz\leq0.
 \end{eqnarray}
Here it is not hard to see that the radius $R_2$ is determined by
the equation (\ref{2-6}).

Since $f(z)\leq g(z)$ if $|z|<R_2$, while $f(z)\geq g(z)$ if
$|z|\geq R_2$, one can obtain from (\ref{2-7}) that
 \begin{eqnarray*}
\int_{\mathbb{R}^n}\left(|z|^{2}-R_{2}^{2}\right)\cdot\left(f(z)-g(z)\right)e^{-\phi(z)}dz\geq0,
 \end{eqnarray*}
which implies
\begin{eqnarray} \label{2-8}
\int_{\mathbb{R}^n}g(z)e^{-\phi(z)}dz\geq\int_{\mathbb{R}^n}f(z)e^{-\phi(z)}dz.
\end{eqnarray}
The inequality (\ref{2-8}) holds because
\begin{eqnarray*}
R_{2}^{2}\int_{\mathbb{R}^n}\left(f(z)-g(z)\right)e^{-\phi(z)}dz&\leq&\int_{\mathbb{R}^n}|z|^{2}\left(f(z)-g(z)\right)e^{-\phi(z)}dz\\
&\leq&0
\end{eqnarray*}
by directly using (\ref{2-7}). On the other hand, by using the
definition of $g(z)$ and (\ref{2-6}), it is sufficient to get
 \begin{eqnarray}  \label{2-9}
 \int_{\mathbb{R}^n}g(z)e^{-\phi(z)}dz=M_{1}\int_{B_{o}(R_2)} e^{-\phi(z)}dz
 \end{eqnarray}
and
\begin{eqnarray} \label{2-10}
M_{2}=M_{1}\int_{\mathbb{R}^n}|z|^{2}e^{-\phi(z)}dz=M_{1}\int_{B_{o}(R_2)}|z|^{2}e^{-\phi(z)}dz.
\end{eqnarray}
Using Lemma \ref{lemma2-1}, one has
 \begin{eqnarray*}
\int_{B_{o}(R_2)}
e^{-\phi(z)}dz\leq\left(\int_{B_{o}(R_2)}|z|^{2}e^{-\phi(z)}dz\right)^{\frac{n}{n+2}}\left(\frac{n+2}{n}\right)^{\frac{n}{n+2}}(C\omega_n)^{\frac{2}{n+2}}.
 \end{eqnarray*}
Substituting (\ref{2-9}) and (\ref{2-10}) into the above inequality
results in
\begin{eqnarray*}
\frac{1}{M_1}\int_{\mathbb{R}^n}g(z)e^{-\phi(z)}dz\leq\left(\frac{M_2}{M_1}\right)^{\frac{n}{n+2}}\left(\frac{n+2}{n}\right)^{\frac{n}{n+2}}(C\omega_n)^{\frac{2}{n+2}},
\end{eqnarray*}
which directly implies
\begin{eqnarray*}
\int_{\mathbb{R}^n}g(z)e^{-\phi(z)}dz\leq\left(CM_{1}\omega_n\right)^{\frac{2}{n+2}}(M_2)^\frac{n}{n+2}\left(\frac{n+2}{n}\right)^{\frac{n}{n+2}}.
\end{eqnarray*}
Together with (\ref{2-8}), the assertion of Lemma \ref{lemma2-2}
follows.
\end{proof}

\begin{remark}
\rm{ It is not hard to see that one can also get the assertions of
Lemmas \ref{lemma2-1} and \ref{lemma2-2} under weaker regularity
assumptions for the potential function $\phi$. For instance,
$\phi\in L^{\infty}$. However, one should know that:
 \begin{itemize}
\item
 If $\phi$ is only $L^{\infty}$, the embedding
$W^{1,2}_{0,\phi}(\Omega)\hookrightarrow L^{2}_{\phi}(\Omega)$ is
compact but the operator $\Delta_{\phi}$ cannot be well-defined.

\item As mentioned in Section \ref{sect2}, if $\phi\in
W^{1,\infty}$, then $\phi$ belongs to SAF of the eigenvalue problem
(\ref{eigen-D11}), which can make sure the existence of the discrete
spectrum and the characterizations for Dirichlet eigenvalues of the
Witten-Laplacian. However, the regularity $\phi\in W^{1,\infty}$ is
not enough to ensure higher regularity of eigenfunctions
$\psi_{i}(\Omega)$ corresponding to the $i$-th Dirichlet eigenvalue
$\lambda_{i,\phi}(\Omega)$, $i=1,2,\cdots$. But, since in the proof
of our main theorem shown in Section \ref{sect4}, we only need to
use the existence of eigenfunctions
$\{\psi_{i,\phi}\}_{i=1}^{\infty}$, which would form an orthonormal
basis in $L^{2}_{\phi}(\Omega)$, lower regularity is acceptable. In
fact, if $\phi\in W^{2,\infty}(\Omega)$, then generally one has that
solutions (i.e. eigenfunctions) to the eigenvalue problem
(\ref{eigen-D11}) were in the space $W^{1,2}_{0,\phi}(\Omega)\cap
L^{2}_{\phi}(\Omega)$. Besides, the regularity of eigenfunctions
would be improved a little bit more if the boundary $\partial\Omega$
of the domain $\Omega$ was assumed to be smooth enough.

\end{itemize}
By the way, if one wants to continuously improve the regularity of
eigenfunctions to the problem (\ref{eigen-D11}), then one has to
make higher-order regularity assumptions for the potential function
$\phi$.
 }
\end{remark}

\section{Proof of the main theorem}  \label{sect4}
\renewcommand{\thesection}{\arabic{section}}
\renewcommand{\theequation}{\thesection.\arabic{equation}}
\setcounter{equation}{0}

Now, we can give a proof of the main theorem.

\begin{proof} [Proof of Theorem \ref{Mtheorem}]
Let $\psi_{i,\phi}(\Omega)$ be an eigenfunction corresponding to the
$i$-th Dirichlet eigenvalue $\lambda_{i,\phi}(\Omega)$ such that
$\{\psi_{i,\phi}\}_{i=1}^{\infty}$ forms an orthonormal basis in
$L^{2}_{\phi}(\Omega)$. That is to say,
$\{\psi_{i}\}_{i=1}^{\infty}$ satisfies
\begin{eqnarray*}
\int_{\Omega}\psi_{i,\phi}(x)\psi_{j,\phi}(x)e^{-\phi(x)}dx=\delta_{ij}
\end{eqnarray*}
and
\begin{eqnarray*}
\left\{
\begin{array}{ll}
\Delta_{\phi}\psi_{i,\phi}+\lambda_{i,\phi}\psi_{i,\phi}=0 \qquad &\mathrm{in}~\Omega,  \\[0.5mm]
\psi_{i,\phi}=0 \qquad &\mathrm{on}~\partial\Omega.
\end{array} \right.
\end{eqnarray*}
Set
\begin{eqnarray*}
\Psi_{\phi}(x,y):=\sum\limits_{i=1}^{k}\psi_{i,\phi}(x)\psi_{i,\phi}(y)
\end{eqnarray*}
for any $x, y\in\Omega$. Then the Fourier transform of $\Psi$ in the
$x$-variable with respect to the weighted volume element
$e^{-\phi}dx$ is given by
 \begin{eqnarray*}
\widehat{\Psi_{\phi}}(z,y)=(2\pi)^{-\frac{n}{2}}\int_{\mathbb{R}^n}\Psi_{\phi}(x,y)e^{ixz}e^{-\phi(x)}dx.
 \end{eqnarray*}
By Plancherel identity, one has
\begin{eqnarray*}
 \int_{\mathbb{R}^n}\widehat{\Psi_\phi}^{2}(z,y)dz=\int_{\mathbb{R}^n}|\Psi_\phi(x,y)|^{2}e^{-2\phi(x)}dx
\end{eqnarray*}
with respect to the weighted measure $e^{-\phi}dx$. By a direct
computation, one has
\begin{eqnarray}  \label{3-1}
\int_{\mathbb{R}^n}|\widehat{\Psi_\phi}(z,y)|^2e^{-\phi(z)}dz&\geq& c \int_{\mathbb{R}^n}\widehat{\Phi_\phi}(z,y)^{2}dz\nonumber\\
&=&c\int_{\mathbb{R}^n}|\Psi_\phi(x,y)|^{2}e^{-2\phi(x)}dx\nonumber\\
&\geq&c^{2}\int_{\mathbb{R}^n}|\Psi_\phi(x,y)|^{2}e^{-\phi(x)}dx,
\end{eqnarray}
with $c=e^{-m_1}$ defined as before. Similarly, one has
\begin{eqnarray}  \label{3-2}
\int_{\mathbb{R}^n}|\widehat{\Psi_\phi}(z,y)|^{2}e^{-\phi(z)}dz\leq
C^{2}\int_{\mathbb{R}^n}|\Psi_\phi(x,y)|^{2}e^{-\phi(x)}dx,
\end{eqnarray}
with $C=e^{-m_2}$ defined as before.

On the other hand, by direct calculations, it gives
\begin{eqnarray} \label{3-3}
\int_{\mathbb{R}^n}|\widehat{\Psi_\phi}(z,y)|^{2}e^{-\phi(y)}dy&=&(2\pi)^{-n}\int_{\mathbb{R}^n}
\left(\int_{\mathbb{R}^n}\Psi_\phi(x,y)e^{ixz}e^{-\phi(x)}dx\right)^{2}e^{-\phi(y)}dy \nonumber\\
&=&(2\pi)^{-n}\int_{\mathbb{R}^n}\left(\int_{\mathbb{R}^n}\sum\limits_{j=1}^{k}\psi_{j,\phi}(x)\psi_{j,\phi}(y)e^{ixz}e^{-\varphi(x)}dx\right)^{2}e^{-\phi(y)}dy\nonumber\\
&=&(2\pi)^{-n}\sum_{j=1}^{k}\sum_{l=1}^{k}\int_{\Omega}\psi_{j,\phi}(y)\psi_{l,\phi}(y)e^{-\phi(y)}dy\times\nonumber\\
&&\qquad\qquad \left|\int_{\Omega}\psi_{l,\phi}(x)e^{ixz}e^{-\phi(x)}dx\right|^{2}\nonumber\\
&=&(2\pi)^{-n}\left|\sum\limits_{l=1}^{k}\int_{\Omega}\psi_{l,\phi}(x)e^{ixz}e^{-\phi(x)}dx\right|^{2}\nonumber\\
&\leq& (2\pi)^{-n}\sum\limits_{l=1}^{k}\left|\int_{\Omega}\psi_{l,\phi}(x)e^{ixz}e^{-\phi(x)}dx\right|^{2}\nonumber\\
&\leq&
(2\pi)^{-n}\int_{\Omega}|e^{ixz}|^{2}e^{-\phi(x)}dx\nonumber\\
&=&(2\pi)^{-n}|\Omega|_{n,\phi},
\end{eqnarray}
where the last inequality in (\ref{3-3}) holds by using the Bessel's
inequality directly. By (\ref{3-1}), one can get
\begin{eqnarray} \label{3-4}
\int_{\mathbb{R}^n}\int_{\mathbb{R}^n}|\widehat{\Psi_\phi}(z,y)|^{2}e^{-\phi(y)}e^{-\phi(z)}dydz&=&\int_{\mathbb{R}^n}\left(\int_{\mathbb{R}^n}|\widehat{\Psi_\phi}(z,y)|^{2}e^{-\phi(z)}dz\right)e^{-\phi(y)}dy\nonumber\\
&\geq& c^{2} \int_{\mathbb{R}^n}\int_{\mathbb{R}^n}|\Psi_\phi(z,y)|^{2}e^{-\phi(y)}e^{-\phi(z)}dydz\nonumber\\
&\geq&c^{2}k.
\end{eqnarray}
Moreover, one also has
 \begin{eqnarray} \label{3-5}
z_j\widehat{\Psi_\phi}(z,y)
&=&(2\pi)^{-n/2}\int_{\mathbb{R}^n}\Psi_\phi(x,y)z_{j} e^{ix\cdot z}e^{-\phi(x)}dx \nonumber\\
&=&(2\pi)^{-n/2}\int_{\Omega}\Psi_\phi(x,y)(-i)\frac{\partial}{\partial x_j}e^{ix\cdot z}e^{-\phi(x)}dx \nonumber\\
&=&i(2\pi)^{-n/2}\int_{\Omega}\left(\frac{\partial}{\partial x_j}\Psi_\phi(x,y)e^{-\phi(x)}\right)e^{ix\cdot z}dx \nonumber\\
&=&\widehat{\left(i\frac{\partial \Psi_{\phi}}{\partial
x_j}-\Psi_{\phi}\frac{\partial \phi}{\partial
x_j}(z,y)\right)_{\phi}},
 \end{eqnarray}
which implies
$|z|^2|\widehat{\Psi_{\phi}}(z,y)|^2=|\widehat{\left(\nabla_x
\Psi_{\phi}-\Psi_{\phi}\nabla_x \phi\right)_{\phi}}|^{2}$.
Therefore, by using (\ref{3-5}), one has
\begin{eqnarray} \label{extra-1}
&&\int_{\mathbb{R}^n}\int_{\mathbb{R}^n}|z|^2|\widehat{\Psi_\phi}(z,y)|^{2}e^{-\phi(y)}e^{-\phi(z)}dydz=
\int_{\mathbb{R}^n}\int_{\Omega}|\widehat{\left(\nabla_x
\Psi_{\phi}-\Psi_{\phi}\nabla_x
\phi\right)_{\phi}}|^{2}e^{-\phi(y)}e^{-\phi(z)}dydz\nonumber\\
&&\qquad \qquad \qquad\qquad  \leq C^{2}
\int_{\mathbb{R}^n}\int_{\mathbb{R}^n}|\nabla_x
\Psi_{\phi}-\Psi_{\phi}\nabla_x \phi|^2e^{-\phi(y)}e^{-\phi(x)}dydx.
\end{eqnarray}
Since $|\nabla_x \Psi_{\phi}-\Psi_{\phi}\nabla_x \phi|^2=|\nabla_x
\Psi_{\phi}|^2-\nabla_x \Psi_{\phi}^2\nabla_x
\phi+|\Psi_{\phi}\nabla_x \phi|^2$, it follows that
 \begin{eqnarray}  \label{extra-2}
&&\int_{\mathbb{R}^n}\int_{\mathbb{R}^n}|\nabla_x
\Psi_{\phi}-\Psi_{\phi}\nabla_x \phi|^2e^{-\phi(y)}e^{-\phi(x)}dydx
\nonumber\\
&& \qquad =\int_{\mathbb{R}^n}\int_{\mathbb{R}^n}(|\nabla_x
\Psi_{\phi}|^2-\nabla_x \Psi_{\phi}^2\nabla_x
\phi+|\Psi_{\phi}\nabla_x \phi|^2)e^{-\phi(y)}e^{-\phi(x)}dydx \nonumber\\
 && \qquad = \int_{\mathbb{R}^n}\int_{\mathbb{R}^n}|\nabla_x \Psi_{\phi}|^{2}e^{-\phi(y)}e^{-\phi(x)}dydx\nonumber\\
&& \qquad\qquad \qquad
+\int_{\mathbb{R}^n}\int_{\mathbb{R}^n}\left(-\nabla_x
\Psi_{\phi}^2\nabla_x \phi+|\Psi_{\phi}\nabla_x
\phi|^{2}\right)e^{-\phi(y)}e^{-\phi(x)}dydx.
 \end{eqnarray}
On one hand, by a direct calculation, one has
\begin{eqnarray} \label{extra-3}
\int_{\mathbb{R}^n}\int_{\mathbb{R}^n}|\nabla_x
\Psi_{\phi}|^{2}e^{-\phi(y)}e^{-\phi(x)}dydx&=&-\int_{\mathbb{R}^n}\int_{\mathbb{R}^n}\nabla_x\left[\nabla_x\Psi_{\phi}\cdot
e^{-\phi(x)}\right]
\Psi_{\phi}e^{-\phi(y)}dxdy\nonumber\\
&=&\sum_{i=1}^{k}\lambda_{i,\phi}(\Omega).
\end{eqnarray}
On the other hand, direct calculations yield
 \begin{eqnarray} \label{extra-4}
&&\int_{\mathbb{R}^n}\int_{\mathbb{R}^n}\left(-\nabla_x
\Psi_{\phi}^2\nabla_x \phi+|\Psi_{\phi}\nabla_x
\phi|^{2}\right)e^{-\phi(y)}e^{-\phi(x)}dydx \nonumber\\
&&\qquad =\int_{\mathbb{R}^n}\int_{\mathbb{R}^n}-\nabla_x
\Psi_{\phi}^2\nabla_x \phi(x)
e^{-\phi(x)}e^{-\phi(y)}dxdy+\int_{\mathbb{R}^n}\int_{\mathbb{R}^n}|\Psi_{\phi}\nabla_x
\phi|^2e^{-\phi(x)}e^{-\phi(y)}dxdy \nonumber\\
&&\qquad
=\int_{\mathbb{R}^n}\int_{\mathbb{R}^n}\Psi_{\phi}^2\nabla_x
\left[\nabla_x
\phi(x)e^{-\phi(x)}\right]dxe^{-\phi(y)}dy+\int_{\mathbb{R}^n}\int_{\mathbb{R}^n}|\Psi_{\phi}\nabla_x
\phi|^2e^{-\phi(x)}dxe^{-\phi(y)}dy \nonumber\\
&&\qquad =
\int_{\mathbb{R}^n}\int_{\mathbb{R}^n}\Psi_{\phi}^2\left(\Delta_x
\phi -\nabla_x^2 \phi
\right)e^{-\phi(x)}dxe^{-\phi(y)}dy+\int_{\mathbb{R}^n}\int_{\mathbb{R}^n}|\Psi_{\phi}\nabla_x
\phi|^2e^{-\phi(x)}dxe^{-\phi(y)}dy \nonumber\\
&&\qquad =
\int_{\mathbb{R}^n}\int_{\mathbb{R}^n}\Psi_{\phi}^{2}(x,y) \Delta_x
\phi(x) e^{-\phi(x)}dxe^{-\phi(y)}dy.
 \end{eqnarray}
Set
$\mathcal{B}:=\int_{\mathbb{R}^n}\int_{\mathbb{R}^n}\Psi_{\phi}^{2}(x,y)
\Delta_x \phi(x) e^{-\phi(x)}dxe^{-\phi(y)}dy$. Substituting
(\ref{extra-2}), (\ref{extra-3}) and (\ref{extra-4}) into
(\ref{extra-1}), we can obtain
 \begin{eqnarray} \label{3-6}
\int_{\mathbb{R}^n}\int_{\mathbb{R}^n}|z|^2|\widehat{\Psi_\phi}(z,y)|^{2}e^{-\phi(y)}e^{-\phi(z)}dydz\leq
C^2\left(\sum\limits_{i=1}^{k}\lambda_{i,_\phi}(\Omega)+\mathcal{B}\right).
 \end{eqnarray}
 Set
\begin{eqnarray*}
f(z):=\int_{\mathbb{R}^n}|\widehat{\Psi_\phi}(z,y)|^{2}e^{-\phi(y)}dy,
\end{eqnarray*}
and then, by applying (\ref{3-3}) and (\ref{3-6}), it is easy to get
\begin{eqnarray*}
0\leq f(z)\leq M_{1},
\qquad\mathrm{with}~M_{1}:=(2\pi)^{-n}|\Omega|_{n,\phi}
\end{eqnarray*}
and
 \begin{eqnarray*}
\int_{\mathbb{R}^n}|z|^{2}f(z)e^{-\phi(z)}dz\leq M_{2},
\qquad\mathrm{with}~M_{2}:=C^2\left(\sum\limits_{i=1}^{k}\lambda_{i,_\phi}(\Omega)+\mathcal{B}\right).
 \end{eqnarray*}
Using Lemma \ref{lemma2-2} directly yields
\begin{eqnarray*}
\int_{\mathbb{R}^n}f(z)e^{-\phi(z)}dz\leq
 \left(C(2\pi)^{-n}|\Omega|_{n,\phi}\cdot\omega_n\right)^{\frac{2}{n+2}}\left[C^2\left(\sum\limits_{i=1}^{k}\lambda_{i,_\phi}(\Omega)+\mathcal{B}\right)\right]^\frac{n}{n+2}\left(\frac{n+2}{n}\right)^{\frac{n}{n+2}},
\end{eqnarray*}
and then, together with (\ref{3-4}), it follows
\begin{eqnarray*}
c^{2}k \leq
 \left(C(2\pi)^{-n}|\Omega|_{n,\phi}\cdot\omega_n\right)^{\frac{2}{n+2}}\left[C^2\left(\sum\limits_{i=1}^{k}\lambda_{i,_\phi}(\Omega)+\mathcal{B}\right)\right]^\frac{n}{n+2}\left(\frac{n+2}{n}\right)^{\frac{n}{n+2}}
\end{eqnarray*}
which implies
\begin{eqnarray}  \label{FR}
\sum\limits_{i=1}^{k}\lambda_{i,_\phi}(\Omega)+\mathcal{B}\geq\left(\frac{c^{n+2}}{C^{n+1}}\right)^{2/n}\frac{n}{n+2}
\frac{4\pi^{2}}{\left(w_{n}|\Omega|_{n,\phi}\right)^{2/n}}\times
k^{(n+2)/n}.
\end{eqnarray}
Since $\Delta\phi\leq\mathcal{A}$ a.e. in $\Omega$, it is not hard
to get that the integral $\mathcal{B}$ satisfies
$\mathcal{B}\leq\mathcal{A}\cdot k$. Substituting this fact into
(\ref{FR}) leads to the assertion of Theorem \ref{Mtheorem}
directly.
\end{proof}

At the end, we wish to use $1$-dimensional examples to explicitly
show that the coefficient $\left(c^{n+2}/C^{n+1}\right)^{2/n}$ in
the right hand side of the estimates given in our main theorem (i.e.
Theorem \ref{Mtheorem}) is necessary.

\begin{example} \label{ex-1}
\rm{ If one chooses $\Omega=(0,L)$ and $\phi(x)=ax$ with a nonzero
constant $a$, then the eigenvalue problem (\ref{eigen-D11})
degenerates into
\begin{eqnarray*}
\left\{
\begin{array}{ll}
u''(x)-au'(x)+\lambda u(x)=0\qquad & \mathrm{in}~(0,L), \\[0.5mm]
u(0)=u(L)=0.
\end{array}
\right.
\end{eqnarray*}
Direct calculations yield that Dirichlet eigenvalues and
corresponding eigenfunctions are
\begin{eqnarray*}
\lambda_{k,\phi}=\frac{a^2}{4}+\frac{k^{2}\pi^{2}}{L^2}, \qquad
u_{k}(x)=e^{\frac{ax}{2}}\sin\frac{k\pi x}{L},\qquad
k\in\mathbb{Z}_{+}.
\end{eqnarray*}
Moreover, in this situation, one has
\begin{eqnarray*}
|\Omega|_{1,\phi}=\int_{0}^{L}e^{-ax}dx=\frac{1-e^{-aL}}{a}.
\end{eqnarray*}
Then it is not hard to verify that Li-Yau type estimates in Theorem
\ref{Mtheorem} and Corollary \ref{coro-1} would be satisfied, while
 would not be satisfied if the coefficient $\left(c^{n+2}/C^{n+1}\right)^{2/n}$ or $n/(n+2)$ was removed.
}
\end{example}

\begin{remark}
\rm{ In Example \ref{ex-1}, if the nontrivial potential $\phi$ was
chosen to be
\begin{itemize}
\item $\phi(x)=ax$ with a nonzero
constant $a$, $x\neq L/2$;

\item or $\phi(x)=ax$ with a nonzero
constant $a$, $x\neq L/4$ and $x\neq 3L/4$,
\end{itemize}
then it is not hard to see that $\phi(x)\in W^{2,\infty}((0,L))$,
and  all the calculations can also be done similarly and explicitly.
Of course, some other nontrivial potential functions $\phi(x)$ in
$1$-dimensional case, whose related calculations are also explicit,
can be constructed, especially in this AI era. Readers, who are
interested in this topic, can use AI tools to find explicit examples
as many as possible.

}
\end{remark}

\vspace{5mm}

\section*{Conflict of interest statement}
\renewcommand{\thesection}{\arabic{section}}
\renewcommand{\theequation}{\thesection.\arabic{equation}}
\setcounter{equation}{0}

The authors state that there is no conflict of interest.

\section*{Data availability statement}
\renewcommand{\thesection}{\arabic{section}}
\renewcommand{\theequation}{\thesection.\arabic{equation}}
\setcounter{equation}{0}

Our manuscript has no associated data.

\section*{AI disclosure statement}
\renewcommand{\thesection}{\arabic{section}}
\renewcommand{\theequation}{\thesection.\arabic{equation}}
\setcounter{equation}{0}

The AI tools, DeepSeek Chat and Claude sonnet 5.5, have been used
for searching related references and giving a hint for the proof of
a special case of Lemma \ref{lemma2-1}. Besides, the computation
involving \emph{the lower/upper incomplete Gamma function} in Remark
\ref{remark-e1} was finished by DeepSeek Chat. The proof of Theorem
\ref{Mtheorem} shown in Section \ref{sect4} of this revised version
of our manuscript has also been checked by DeepSeek Chat and Claude
sonnet 5.5.

\section*{Acknowledgments}
\renewcommand{\thesection}{\arabic{section}}
\renewcommand{\theequation}{\thesection.\arabic{equation}}
\setcounter{equation}{0} \setcounter{maintheorem}{0}

This research was supported in part by the NSF of China (Grant Nos.
11801496, 11926352 and 12626639), the Fok Ying-Tung Education
Foundation (China), the Key Project of Jiangxi Provincial Natural
Science Foundation (Grant No. 20252BAC250003), the Project of
Jiangxi Provincial Natural Science Foundation (Grant No.
20262BAC240205), Hubei Key Laboratory of Applied Mathematics (Hubei
University), and Key Laboratory of Intelligent Sensing System and
Security (Hubei University), Ministry of Education.

\end{document}